\documentclass[11pt,a4paper]{article}
\usepackage{iftex                  }
\ifPDFTeX
  \usepackage[T1]{fontenc}
  \usepackage{lmodern}
\fi
\usepackage[margin=26mm]{geometry}
\usepackage{amsmath,amssymb,amsthm,mathtools,mathrsfs}
\usepackage{enumitem}
\usepackage{stmaryrd}
\usepackage{xcolor}
\usepackage[unicode,hidelinks]{hyperref}
\usepackage[capitalise,nameinlink]{cleveref}
\usepackage[nocompress]{cite}

\setlist{nosep}
\numberwithin{equation}{section}
\allowdisplaybreaks

\usepackage{tikz}
\usetikzlibrary{arrows.meta,decorations.markings}

\newtheorem{proposition}{Proposition}[section]

\newtheorem{lemma}[proposition]{Lemma}

\theoremstyle{definition}
\newtheorem{definition}[proposition]{Definition}
\theoremstyle{remark}

\newtheorem{remark}[proposition]{Remark}

\theoremstyle{plain}
\newtheorem{mainthm}{Theorem}

\crefname{thm}{Theorem}{Theorems}
\crefname{mainthm}{Theorem}{Theorems}
\crefname{fixedremark}{Remark}{Remarks}

\newcommand{\Ric}{\operatorname{Ric}}
\newcommand{\Hess}{\operatorname{Hess}}
\newcommand{\tr}{\operatorname{tr}}
\newcommand{\Div}{\operatorname{div}}

\newif\ifglobalpart
\globalpartfalse

\title{Uniqueness of Axisymmetric Static Triples on $\mathbb{S}^2\times I$}
\author{Baohua Tian\thanks{Courant Institute, New York University, 251 Mercer St, New York, NY
10012, USA. Email: \texttt{bt2614@nyu.edu}}}
\date{2026/12}

\begin{document}
\maketitle

\begin{abstract}
We classify smooth static triples $(M,g,u)$ with positive cosmological constant on $\mathbb{S}^2\times I$ that admit the standard $SO(2)$-symmetry on $\mathbb{S}^2$ and whose boundary consists of two nondegenerate horizons.
Up to isometry and rescaling of the lapse, every such triple is a Schwarzschild--de Sitter triple or the Nariai triple.
Our argument is based on an appropriate choice of the conformal coordinates, as well as a maximum principle on the self-dual Weyl tensor.
\end{abstract}

\tableofcontents

\section{Introduction}\label{sec:intro}
The classification of static spacetimes is a fundamental question in general relativity.
There are many classification results in the cases $\Lambda = 0$ \cite{Isr67,BMA87,CCH12} and $\Lambda<0$ \cite{BGH84,CS01,GSW03}. Here $\Lambda$ is the cosmological constant.
However, the $\Lambda>0$ case remained unclear for many years.
Recall that a four-dimensional vacuum static spacetime is a Lorentzian manifold $(M^4,g^4)$ of the form
\begin{equation*}
    M^4 = \mathbb{R}_{t}\times M,\quad g^4=-u^2 dt^2 + g\text{ in }(M^4)^{\circ}.
\end{equation*}
Here $(M,g)$ is a three-dimensional smooth Riemannian manifold with boundary and $u$ is a smooth function on $M$ and $g^4$ satisfies the vacuum Einstein equation
\begin{equation}\label{eqn:static_four_eqn}
    \Ric(g^4)=\Lambda g^4.
\end{equation}
Here $(M^4,g^4)$ is uniquely determined by $(M,g,u)$.
By writing \eqref{eqn:static_four_eqn} in terms of $(M,g,u)$ we have the following definition.
\begin{definition}\label{def:static_triple}
    A three-dimensional \textbf{static triple} with cosmological constant $\Lambda$ consists of a smooth, compact, connected Riemannian three-manifold $(M,g)$ with boundary and a smooth function $u$ on $M$, called the \textbf{lapse}, such that
\begin{equation}\label{eqn:static}
 \Hess_g u=u(\Ric_g-\Lambda g),\qquad \Delta_g u=-\Lambda u
\end{equation}
with $u>0$ in $M^\circ$, and $u=0$, $du\neq0$ on $\partial M$. The boundary components are called (nondegenerate) \textbf{horizons}.
The \textbf{surface gravity} $\kappa:=|du|_g$ is a positive constant on each horizon $H$: for every $X\in TH$ we have $X(|du|_g^2)=2\Hess_g u(X,\nabla u)=0$ on $H$ by \eqref{eqn:static}, since $u=0$ there.
\end{definition}
The three classes of examples below go back to de Sitter \cite{dS17}, Kottler \cite{Kot18} and Nariai \cite{Nar50,Nar51}:
\begin{itemize}
    \item the de Sitter (dS) triple
    \begin{equation*}
        \bigl(\ \bar{\mathbb{B}}^3(\sqrt{\frac{3}{\Lambda}}),\ \frac{dr^2}{f(r)}+r^2\gamma_{\mathbb{S}^2},\ \sqrt{f(r)}\ \bigr)
    \end{equation*}
    where $f(r)=1-\frac{\Lambda}{3}r^2$, and $\gamma_{\mathbb{S}^2}$ is the round metric on $\mathbb{S}^2$;
    \item the Schwarzschild--de Sitter (SdS) triples
    \begin{equation*}
        \bigl(\ [r_b,r_c]\times \mathbb{S}^2,\ \frac{dr^2}{f_m(r)}+r^2\gamma_{\mathbb{S}^2},\ \sqrt{f_m(r)}\ \bigr)
    \end{equation*}
    where $0<m<\frac{1}{3\sqrt\Lambda}$ and $r_b<r_c$ are the two positive roots of $f_m(r)=1-\frac{2m}{r}-\frac{\Lambda}{3}r^2$;
    \item the Nariai triple
    \begin{equation*}
        \bigl(\ [0,\pi]_x\times \mathbb{S}^2,\ \frac1\Lambda\big(dx^2+\gamma_{\mathbb{S}^2}\big),\ \sin x\ \bigr).
    \end{equation*}
\end{itemize}

The classification of static triples has a long history. Kobayashi \cite{Kob82} and Lafontaine \cite{Laf83} classified locally conformally flat static triples;
in dimension three such a triple with positive scalar curvature is covered by the round hemisphere, the Nariai triple or an SdS triple (see \cite[Theorem~1]{Amb17}).
For static triples with connected boundary, Boucher, Gibbons and Horowitz \cite{BGH84} and Shen \cite{Shen97} proved a sharp area bound for the horizon, with equality achieved only on the de Sitter hemisphere.
Ambrozio \cite{Amb17} obtained classification results under curvature conditions and described the Riemannian Einstein four-manifold associated with a static triple, which in general has conical singularities.
Borghini and Mazzieri \cite{BM18,BM20} introduced a notion of mass for static triples with $\Lambda>0$, characterized dS as the only triple of zero mass, and proved sharp area bounds for horizons, from which they deduced a uniqueness result for Schwarzschild--de Sitter.
Borghini, Chru\'sciel and Mazzieri \cite{BCM23} found a criterion of $\text{MAX}(u)$, the maximum set of $u$, that can classify static triples. They proved that a static triple is SdS if the maximum set of $u$ separates $M$ into an outer and an inner region with the same subextremal virtual mass.
Katona and Lucietti \cite{KL24} showed that an analytic vacuum spacetime with $\Lambda>0$ containing a static extremal horizon with maximally symmetric compact cross-sections is locally isometric to the extremal SdS solution or to the Nariai solution.

Without a restriction on the number of horizons, uniqueness fails. Dias, Gibbons, Santos and Way \cite{DGSW23} provided numerical evidence for the existence of static black binaries in de Sitter spacetime.
Using perturbative approaches, LeFloch and Rozoy constructed axisymmetric static triples on a ball with two balls removed by adding two small black holes to a background dS triple near the center \cite{LR26a}.
They also constructed an axisymmetric static triple with four horizons by adding two small black holes to a standard SdS triple near antipodal points on $\text{MAX}(u)$ \cite{LR26b}.
McCormick found a rich family of axisymmetric static triples \cite{McC26} by gluing $n$ small black holes with arbitrary prescribed mass ratios along the axis of a background dS or SdS triple. 
He also established the infinitesimal rigidity of subextremal SdS solutions within the symmetry class considered in his work, with both surface gravities fixed \cite[Theorem~4.2]{McC26}.
Ozuch \cite{Ozu26} obtained, by Wick rotation of positive Einstein four-manifolds, static axisymmetric spacetimes with arbitrarily many horizons of equal surface gravity.
Ozuch \cite{Ozu26}, Li and Sun \cite{LS26}, and Broder and Lafuente \cite{BL26} independently constructed  positive $\mathbb{T}^2$-invariant Einstein metrics on $\#_m(\mathbb{S}^2\times\mathbb{S}^2)$.
Chu and Stern \cite{CS26} gave a variational proof of this result.
The uniqueness of the product Einstein metric up to scaling and isometry on $\mathbb{S}^2 \times \mathbb{S}^2$ under toric symmetry was established by Li and Sun \cite{LS26} and Broder and Lafuente \cite{BL26}.

Throughout this paper we assume $\Lambda>0$ fixed and $M \cong\mathbb{S}^2 \times [0,1]$. We write $H_L:=\mathbb{S}^2\times\{0\}$ and $H_R:=\mathbb{S}^2\times\{1\}$, and denote by $\kappa_j$ the surface gravity of $H_j$, $j=L,R$. A static triple $(M,g,u)$ is called \textbf{axisymmetric} if $(g,u)$ is invariant under the standard rotation action of $SO(2)$ on the $\mathbb{S}^2$ factor.
When $\kappa_L=\kappa_R$, the Euclidean lift $g+u^2d\tau^2$ with $\tau$ of period $2\pi/\kappa_L$ closes up to a smooth $\mathbb{T}^2$-invariant Einstein metric on $\mathbb{S}^2\times\mathbb{S}^2$, and in this case \cref{thm:main} follows from the uniqueness theorem of \cite{BL26}.
For SdS, however, $\kappa_L\neq\kappa_R$, so for every choice of period the lift has a cone singularity along at least one horizon (cf.\ \cite{Amb17}).

In this paper, we extend the strategy of Broder and Lafuente to show the rigidity of axisymmetric static triples on $\mathbb{S}^2 \times [0,1]$.

\begin{mainthm}\label{thm:main}
    Let $\Lambda>0$ and let $(M,g,u)$ be an axisymmetric static triple with cosmological constant $\Lambda$, with $M\cong \mathbb{S}^2 \times [0,1]$. Then, up to isometry and multiplication of $u$ by a positive constant, $(M,g,u)$ is an SdS triple or the Nariai triple.
\end{mainthm}

We briefly describe the key steps of the proof:
\begin{enumerate}
    \item The orbit space is conformal to a flat rectangle $D$ by the conformal mapping theorem for marked quadrilaterals \cite[Ch.~I, \S2.4]{LV73}.
        The horizons and the axes are mapped to vertical and horizontal edges.
        Then we convert the problem to a PDE problem on $D$. The Einstein four-metric $G$ is diagonal in these rectangle coordinates.
        See details in \cref{sec:conformal_coord}.
    \item Applying the maximum principle to the eigenvalue $-e$ of the self-dual Weyl tensor $\mathcal{W}$ along the rotating direction yields $e>0$.
    \item $Q_D$ is a normalized ratio of eigenvalues (well defined since $e>0$). $Q_D =1$ if and only if $\mathcal{W}$ has eigenvalues $(-e,-e,2e)$.
    \begin{itemize}
        \item Boundary conditions and the $SO(2)$-symmetry imply the ratio of eigenvalues $Q_D=1$ on the horizons and the axes respectively.
        \item By applying the maximum principle to Derdzi\'nski's eigenvalue identities \cite{Der83}, as presented in \cite[\S2, Step~1]{Wu21}, we obtain $Q_D\leq 1$.
        \item Thanks to the Gauss--Bonnet theorem, an integral identity implies $Q_D=1$ everywhere.
    \end{itemize}
    See details in \cref{sec:weyl_eigen}.
    \item Derdzi\'nski's theorem \cite{Der83} is then applied to show $G$ is locally conformal to a K\"ahler metric.
    \cref{prop:separation_metric} separates variables, and we conclude the proof by showing the metric is locally conformally flat with Kobayashi and Lafontaine's result \cite{Kob82,Laf83}.
    See details in \cref{sec:main_proof}.
\end{enumerate}
\begin{remark}
    Our maximum principle arguments and integral identities of eigenvalues of $W^+$ are closely related to those of Li and Sun \cite[\S7.1]{LS26}.
    When $\kappa_L \neq \kappa_R$, there is a cone-angle singularity on the Euclidean lift, equivalently we obtained a classification result for $\mathbb{T}^2$-invariant Einstein metrics with conical singularities on $\mathbb{S}^2\times \mathbb{S}^2$.
\end{remark}

Throughout this paper, $\mathbb{S}^m(r)$ denotes the $m$-dimensional sphere of radius $r$, and $\mathbb{S}^m=\mathbb{S}^m(1)$.
Our curvature conventions are $R(X,Y)Z:=\nabla_X \nabla_Y Z - \nabla_Y \nabla_X Z -\nabla_{[X,Y]}Z$, $R_{abcd}:=g(R(e_a,e_b)e_c,e_d)$, $\Ric_{ab}=g^{cd}R_{cabd}$ and $(\mathcal{R}\omega)_{ab}:=-\frac{1}{2}R_{abcd}\omega_{cd}$ for orthonormal frame so that $\mathcal{R}=Id$ on the unit sphere.

\section{Conformal Coordinates}\label{sec:conformal_coord}

\begin{lemma}\label{lem:horizon_collar}
    Let $\rho_j$ be the distance to $H_j$, and let $(\rho_j,y)\in[0,\varepsilon_0)\times H_j$ be the collar coordinates near $H_j$.
    Then the metric and the lapse near $H_j$ take the form
    \begin{equation}\label{eqn:collar_form}
        g(\rho_j,y)=d\rho_j^2 + \sigma(\rho_j^2,y),\qquad u(\rho_j,y)=\rho_j\kappa_j + \rho_j^3c_j(\rho_j^2,y)
    \end{equation}
    Moreover, if $K_j$ denotes the Gauss curvature of $\sigma_j:=\sigma|_{H_j}$, then
    \begin{equation}\label{eqn:ric_horizon}
        \Ric(g)|_{TH_j}=\frac{1}{2}(K_j + \Lambda)\sigma_j\qquad \Ric(g)(\partial_{\rho_j},TH_j)=0.
    \end{equation}
\end{lemma}
In other words, near each horizon the metric admits a local even extension and the lapse a local odd extension across the horizon.
The construction of the collar coordinates and the proof of \cref{lem:horizon_collar} are given in \cref{app_sec:collar}.

Consider the lift
\begin{equation*}
    \mathcal{X}:=M\times \mathbb{S}_{\tau}^1/\{(x,\tau_1)\sim (x,\tau_2)\mid x\in \partial M\},\qquad G:=g + u^2 d\tau^2 .
\end{equation*}
Let $M_{reg}:=M^\circ\setminus\{\text{rotation axes}\}$ and $\mathcal{X}_{reg}:=\mathrm{pr}^{-1}(M_{reg})$, where $\mathrm{pr}:\mathcal{X} \to M$ is the canonical projection.

\begin{tikzpicture}[
    line join=round,
    every node/.style={inner sep=1.5pt},
    back/.style={densely dashed, gray},
    tip/.style={-{Stealth[length=4pt,width=3.5pt]}},
    pole/.style={circle, fill, inner sep=0pt, minimum size=3pt},
    rot/.pic={\draw[-{Stealth[length=3pt,width=3pt]}] (0.17,0) arc[start angle=0, end angle=300, radius=0.17];},
  ]

  \draw[thick] (0,0) rectangle (2.2,2.2);
  \node at (1.1,1.1) {$D^{\circ}$};
  \node[left]  at (0,1.65)   {$H_L$};
  \node[right] at (2.2,1.65) {$H_R$};
  \node[above] at (1.1,2.2)  {\small axis};
  \node[below] at (1.1,0)    {\small axis};

  \pic at (-0.38,0.6) {rot};
  \node[left] at (-0.58,0.6) {$\partial_\tau$};
  \pic at (1.75,-0.32) {rot};
  \node[right] at (1.95,-0.32) {$\partial_\phi$};
  \node at (1.1,-0.95) {$(D,h)$};

  \begin{scope}[xshift=5.0cm]
    \draw[thick] (0,2.2) -- (3,2.2);
    \draw[thick] (0,0) -- (3,0);
    \draw[thick] (0,1.1) ellipse[x radius=0.32, y radius=1.1];
    \draw[thick] (3,0) arc[start angle=-90, end angle=90, x radius=0.32, y radius=1.1];
    \draw[back]  (3,2.2) arc[start angle=90, end angle=270, x radius=0.32, y radius=1.1];
    \draw[back]  (1.0,2.2) arc[start angle=90, end angle=270, x radius=0.32, y radius=1.1];
    \draw[tip]   (1.0,0) arc[start angle=-90, end angle=60, x radius=0.32, y radius=1.1];
    \node[right] at (1.33,1.55) {$\partial_\phi$};
    \node at (2.15,0.85) {$M_{reg}$};
    \node[below] at (0,-0.05) {$H_L$};
    \node[below] at (3,-0.05) {$H_R$};
    \node at (1.5,-0.95) {$(M,g)$};
  \end{scope}
  \begin{scope}[xshift=10.6cm, yshift=1.1cm]
    \draw[thick] (0,0) circle[radius=1.0];
    \draw[back]  (1.0,0) arc[start angle=0, end angle=180, x radius=1.0, y radius=0.3];
    \draw[tip]   (-1.0,0) arc[start angle=180, end angle=340, x radius=1.0, y radius=0.3];
    \node[below] at (0.1,-0.3) {$\partial_\phi$};
    \node[pole] at (0,1.0) {};
    \node[pole] at (0,-1.0) {};
    \node at (1.5,0) {$\times$};
    \begin{scope}[xshift=3.0cm]
      \draw[thick] (0,0) circle[radius=1.0];
      \draw[back]  (1.0,0) arc[start angle=0, end angle=180, x radius=1.0, y radius=0.3];
      \draw[tip]   (-1.0,0) arc[start angle=180, end angle=340, x radius=1.0, y radius=0.3];
      \node[below] at (0.1,-0.3) {$\partial_\tau$};
      \node[pole] at (0,1.0) {};
      \node[pole] at (0,-1.0) {};
      \node[above] at (0,1.05)  {$H_L$};
      \node[below] at (0,-1.05) {$H_R$};
    \end{scope}
    \node at (1.5,-2.05) {$(\mathcal{X},G)$};
  \end{scope}

  \draw[tip] (4.3,1.1) -- (3.55,1.1) node[midway, above] {$/SO(2)$};
  \draw[tip] (9.25,1.1) -- (8.65,1.1) node[midway, above] {$/\mathbb{S}^1_\tau$};
\end{tikzpicture}

\begin{lemma}\label{lem:+1dim_arguement}
    On $\mathcal{X}_{reg}$ we have $\Ric(G)-\Lambda G = 0$.
\end{lemma}
\begin{proof}
    By \eqref{eqn:static} we have
    \begin{align*}
        (\Ric_G)_{ij}&=(\Ric_g)_{ij}-(u^{-1}\Hess_g u)_{ij} = \Lambda g_{ij}\\
        (\Ric_G)_{\tau\tau}&=-u\Delta_g u = \Lambda u^2
    \end{align*}
    and the mixed components $(\Ric_G)_{i\tau}$ vanish.
\end{proof}

\begin{proposition}\label{prop:conformal_coord}
Let $D=[0,\pi]^2$ and call a function on $D$ \textbf{even smooth} if it is the
restriction of a $\mathbb{Z}_2^2$-invariant smooth function on $\mathbb{T}^2$ to a quarter, where
$\mathbb{Z}_2^2$ is generated by reflecting across the $y$-axis and the $x$-axis.
There exist $\mu>0$, even smooth functions $a,a_U,a_V$ on $D$, and an isometry $\Phi\colon D^\circ\times \mathbb{S}^1_\phi\to M_{reg}$ that commutes with the $SO(2)$ action such that:
\begin{enumerate}
\item $\Phi^*g=\exp(2a)\gamma_{\mu}+V^2d\phi^2$ and $\Phi^*u=U$ where $\gamma_{\mu}:=\mu^2 dx^2 + dy^2$, $U=\exp(a_U)\sin x$ and $V=\exp(a_V)\sin y$;
\item $\Phi$ extends continuously to the closed square, sending
      $\{x=0\}$, $\{x=\pi\}$ to $H_L,H_R$ and $\{y=0\}$, $\{y=\pi\}$ to the two axes;
\item $a_U=a+\log(\kappa_L\mu)$ on $x=0$, $a_U=a+\log(\kappa_R\mu)$ on $x=\pi$,
      and $a_V=a$ on $y=0,\pi$;
\item $\int_D K\,dA_h=0$, where $K$ is the Gauss curvature of $h:=\exp(2a)\gamma_\mu$.
\end{enumerate}
\end{proposition}
\begin{proof}
    Step 1: there is a surface $\Omega\subset M_{reg}$ orthogonal to $J$.

    Let $J$ be the Killing field of $M$ generating the rotation. For convenience we compute on the lift $(\mathcal{X}_{reg},G)$.
    Let $T:=\partial_{\tau}$ be the time Killing field. Since $J$ preserves $u$, it is also a Killing field of $G$, and $[J,T]=0$ because $G$ is $\tau$-invariant.
    We orient $\mathcal{X}_{reg}$ by $\mathrm{vol}_G=u\,d\tau\wedge \mathrm{vol}_g$.
    Since $J$ is a Killing field of $G$, we have $d^*J^\flat=0$ and $\nabla^*\nabla J=\Ric_G(J)$, so the Bochner--Weitzenb\"ock formula $dd^*+d^*d=\nabla^*\nabla+\Ric_G$ on $1$-forms (see e.g.\ \cite{Pet16}) gives
    \begin{equation}\label{eqn:Bochner_Killing}
        d^* dJ^\flat=2\Ric_G(J)^{\flat}=2\Lambda J^\flat
    \end{equation}
    Hence $d *_G dJ^\flat = 2\Lambda *_G J^\flat = 2\Lambda\iota_J \mathrm{vol}_G$.
    Since $J$ and $T$ are commuting orientation-preserving Killing fields, $\mathcal{L}_J$ and $\mathcal{L}_T$ annihilate $*_G dJ^\flat$, so Cartan's formula gives
    \begin{equation*}
        d(\iota_T \iota_J *_G dJ^\flat)=\iota_T \iota_J d*_G dJ^\flat = 2\Lambda\iota_T \iota_J \iota_J \mathrm{vol}_G=0
    \end{equation*}
    Since $\mathcal{X}_{reg}$ is connected, $\iota_T \iota_J *_G dJ^\flat$ is a constant $c_*$.
    Returning to the three-dimensional $M_{reg}$, we have $*_G dJ^\flat = u\,d\tau\wedge*_g dJ^\flat$, hence
    \begin{equation*}
        \iota_T \iota_J *_G dJ^\flat = \iota_T (-u (*_g dJ^\flat)(J)d\tau)=-u (*_g dJ^\flat)(J)=-u*_g(J^\flat\wedge dJ^\flat)
    \end{equation*}
    The left-hand side is the constant $c_*$, while $u\to 0$ at the horizons, so $c_*=0$; since $u>0$ in $M_{reg}$, we obtain $J^\flat\wedge dJ^\flat = 0$.
    Let $\eta:=V^{-2}J^\flat$, where $V=|J|$. Then $\eta(J)=1$, so Cartan's formula gives $\iota_J d\eta = \mathcal{L}_J \eta - d(\eta(J))=0$; moreover $\eta\wedge d\eta=V^{-4}J^\flat\wedge dJ^\flat=0$, hence $d\eta = \iota_J(\eta\wedge d\eta) + \eta\wedge \iota_J (d\eta)=0$.
    By the Frobenius theorem, $\ker \eta = J^{\perp}$ is integrable.
    The base of the circle bundle $M_{reg}\to M_{reg}/\mathbb{S}^1$ is diffeomorphic to the disc $\mathbb{D}^2$, which is contractible, so the bundle is trivial.
    Since $d\eta=0$ and $\int\eta =2\pi$ along every fiber, there is a global angle coordinate $\phi: M_{reg}\to \mathbb{S}^1$ with $d\phi=\eta$.
    We take the integral surface $\Omega:=\phi^{-1}(1)$ and set $h:=g|_{\Omega}$; then $g=h + V^2 d\phi^2$.

    Step 2: even smoothness on $\Omega$.
    \begin{enumerate}
        \item Near the horizons: since $\nu_j$ is invariant under the $SO(2)$ action, the collar distance $\rho_j$ is also invariant, so the reflection $\rho_j \mapsto -\rho_j$ of the even extension in \cref{lem:horizon_collar} commutes with the action and descends to the quotient $\Omega$.
        Thus $h,V$ are even and $U$ is odd in $\rho_j$, with $\partial_{\rho_j} U=\kappa_j$.
        \item Near the axes: in polar coordinates around an axis, invariant smooth functions are smooth functions of $(\rho_{\text{axis}}^2,z)$, where $\rho_{\text{axis}}$ is the distance to the axis and $z$ is a coordinate along the axis.
        Thus $h,U$ are even and $V$ is odd in $\rho_{\text{axis}}$, with $\partial_{\rho_{\text{axis}}} V=1$ since the standard action rotates the normal plane of the axis with weight one, so that $|J|=\rho_{\text{axis}}+O(\rho_{\text{axis}}^3)$ along normal geodesics.
        \item At the corners, i.e.\ near a pole of $H_j$, \cref{lem:horizon_collar} extends $g$ evenly across $H_j$ and the axis continues as the normal geodesic through the pole.
        By the previous arguments, in this neighborhood components of $h$, $U$, $V$ admit a joint extension.
        \item Reflecting across the horizons and the axes, we obtain a smooth torus $(\mathbb{T}^2,\tilde{h})$.
        If $\zeta$ is a vector field on $\mathbb{T}^2$ tangent to $\partial \Omega$, then by reflection symmetry $\nabla_{\zeta}^{\tilde{h}}\zeta$ has no normal component along each horizon and each axis, so each rod of $\partial \Omega$ is a geodesic of $(\mathbb{T}^2,\tilde{h})$.
        Each corner angle is a quarter of $2\pi$, i.e.\ $\frac{\pi}{2}$.
    \end{enumerate}

    Step 3: $(\Omega,h)$ is conformal to a flat rectangle.

    The surface $(\Omega,h)$ is a simply connected Riemann surface whose closure in the reflected torus $\mathbb T^2$ is a closed disc bounded by four smooth geodesic arcs.
    By uniformization, the universal cover of the reflected torus is conformally equivalent to $\mathbb{C}$.
    The closed disc $\bar\Omega$ lifts to the closure of a Jordan domain in this plane, with its four corners in the prescribed cyclic order.
    By the conformal mapping theorem for marked quadrilaterals \cite[Ch.~I, \S2.4]{LV73}, there exist a unique $\mu>0$ and a homeomorphism $\psi: \bar\Omega\to[0,\pi\mu]\times[0,\pi]$, conformal in the interior, sending the horizons to the vertical sides and the axes to the horizontal sides in the prescribed order.
    For the boundary correspondence and the construction of the rectangle map, see \cite[Ch.~6, \S\S1.2 and 2.3]{Ahl21}.
    Since the rods of $\partial\Omega$ and of the rectangle are fixed sets of anticonformal isometric reflections, $\psi$ extends by Schwarz reflection to a continuous $\mathbb{Z}_2^2$-equivariant map $\tilde\psi$ from $(\mathbb{T}^2,\tilde{h})$ onto the flat torus $\mathbb R^2/(2\pi\mu\mathbb Z\times 2\pi\mathbb Z)$, holomorphic off the reflection curves.
    By Morera's theorem in local isothermal coordinates of the smooth metric $\tilde h$ we can prove $\tilde\psi$ is holomorphic near points on the reflection curves.
    As a result $\tilde{\psi}$ is holomorphic everywhere, hence a $\mathbb{Z}_2^2$-equivariant conformal diffeomorphism.
    Writing $t=\mu x$, we obtain $h=\exp(2a)(\mu^2dx^2+dy^2)$ with $a$ $\mathbb{Z}_2^2$-invariant and smooth, i.e.\ even smooth.

    Step 4: boundary behavior.
    
    As $x\to x_0\in\{0,\pi\}$ and $y\to y_0\in\{0,\pi\}$, respectively, we have
    \begin{align*}
        \rho_j(x,y)&\sim \mu \exp(a(x_0,y)) \sin x,\quad x\to x_0=0,\pi\\
        \rho_{\text{axis}}(x,y)&\sim  \exp(a(x,y_0)) \sin y,\quad y\to y_0 =0,\pi
    \end{align*}
    Combining this with Step~2, we get $a_U=a+\log(\kappa_L\mu)$ on $x=0$, $a_U=a+\log(\kappa_R\mu)$ on $x=\pi$, and $a_V=a$ on $y=0,\pi$.
    By Step~2, $U$ is odd across the horizons and even across the axes, $V$ is even across the horizons and odd across the axes, and both vanish to first order with the slopes above; hence $\frac{U}{\sin x}$ and $\frac{V}{\sin y}$ are positive even smooth functions on $D$, and so are $a_U,a_V$.

    Finally, since $K\,dA_h=-\Delta_{\gamma_\mu}a\,dA_{\gamma_\mu}$ and $a$ extends to a smooth function $\tilde a$ on the flat torus $(\mathbb{T}^2,\tilde{\gamma}_\mu)$,
    \begin{equation}\label{eqn:curvature_integral_0}
        \int_{D}K\, dA_h=-\frac{1}{4}\int_{\mathbb{T}^2}\Delta_{\tilde{\gamma}_\mu}\tilde a\, dA_{\tilde{\gamma}_\mu}=0.
    \end{equation}
\end{proof}

\begin{lemma}\label{lem:eqn_in_conformal_coord}
    Let $h$ be the metric $\exp(2a)(\mu^2 dx^2 + dy^2)$ on $D^\circ$, and define
    \begin{gather*}
        \xi:= UV,\quad l:=\log\xi,\quad s:=\log\frac{V}{U},\quad p:=d\log U,\quad q:=d \log V,\\
        A:=U^{-1}\Hess_h U,\quad C:= V^{-1}\Hess_h V,\quad S:=ds,\quad L:=dl.
    \end{gather*}
    Throughout, inner products, norms, traces, divergences and Laplacians are taken with respect to $h$ unless a subscript indicates otherwise.
    For $g$ and $u$ as in \cref{prop:conformal_coord}, on $D^\circ$ \eqref{eqn:static} is equivalent to
    \begin{equation}\label{eqn:translated_static}
        K=-\langle p,q\rangle,\quad A+C=(K-\Lambda)h,\quad \tr_h A = \tr_h C = K-\Lambda
    \end{equation}
    Moreover, the following identities hold:
    \begin{equation}\label{eqn:more_relations}
        \Delta_h \xi = -2\Lambda \xi,\quad \Div_h(\xi \nabla_h s)=0,\quad |S|_h^2 - |L|_h^2 = 4K.
    \end{equation}
\end{lemma}
The proof of \cref{lem:eqn_in_conformal_coord} is given at the end of \cref{app_sec:collar}. From now on we work on $D$.

\section{Eigenvalues of the Weyl tensor}\label{sec:weyl_eigen}
On $(\mathcal{X}_{reg},G)$ we use the global orthonormal coframe $(\theta^0:=Ud\tau,\theta^1:=\mu \exp(a) dx,\theta^2:=\exp(a) dy, \theta^3:=Vd\phi)$.
We orient $\mathcal{X}_{reg}$ by $\theta^0\wedge\theta^1\wedge\theta^2\wedge\theta^3$ and use the inner product on $2$-forms for which $\{\theta^a\wedge\theta^b\}_{a<b}$ is orthonormal.
Let $\mathcal{V}_\pm$ be the eigenspaces of $*_G$ acting on $\Lambda^2(\mathcal{X}_{reg})$ with eigenvalues $\pm1$.
Then $\mathcal{V}_+ = \text{span}\{v^1,v^2,v^3\}$, where the $2$-forms $v^i:=\frac{1}{\sqrt{2}}(\theta^0 \wedge \theta^i + *_G(\theta^0 \wedge \theta^i))$ are orthonormal.
Let $\mathcal{W}$ denote the Weyl curvature operator restricted to $\mathcal{V}_+$.

\begin{lemma}\label{lem:eigenvalue_of_w}
    The eigenvalues of $\mathcal{W}$ on $\mathcal{V}_+$ are $-e,\frac{e}{2}-b,\frac{e}{2}+b$, where $e:=\frac{\Lambda}{3}-K$, $B:=\frac{A-C}{2}$, $b^2:=\frac{1}{2}|B|^2=\frac{1}{2}\tr B^2$ and $b\geq 0$.
\end{lemma}

\begin{proof}
    Since $G$ is Einstein (\cref{lem:+1dim_arguement}), its curvature tensor decomposes as
    \begin{equation}\label{eqn:weyl_tensor}
        R=W + \frac{\Lambda}{6}G\owedge G
    \end{equation}
    where $(h\owedge k)_{abcd}:=h_{ad}k_{bc}+h_{bc}k_{ad}-h_{ac}k_{bd}-h_{bd}k_{ac}$, so $\mathcal{W}=\mathcal{R}-\frac{\Lambda}{3}\mathrm{Id}$ on $\mathcal{V}_+$.
    For the warped product $G=g+u^2d\tau^2$ we have $R_{0ij0}=-u^{-1}(\Hess_g u)_{ij}$ and $R_{0ijk}=0$.
    Setting $w_i:=\frac{1}{\sqrt{2}}(\theta^0 \wedge \theta^i - *_G(\theta^0 \wedge \theta^i))$, we obtain
    \begin{equation*}
        \mathcal{R}(v_i \pm w_i)=-u^{-1}(\Hess_g u)_{ij}(v_j \pm w_j )
    \end{equation*}
    because $\mathcal R$ commutes with $*_G$ for the Einstein metric $G$, i.e.\ $\mathcal{R} * (\theta^0 \wedge \theta^i)=*\mathcal{R} (\theta^0 \wedge \theta^i)$.
    Adding the two equations, we see that in the basis $\{v_i\}$ of $\mathcal{V}_+$ the matrix of $\mathcal{R}$ is $\mathcal{R}_{ij} = -u^{-1}(\Hess_g u)_{ij}=\Lambda \delta_{ij}-\Ric_{ij}$, hence $\mathcal{W}=\mathcal{R}-\frac{\Lambda}{3}\mathrm{Id} = -(\Ric_g - \frac{2\Lambda}{3}g)$.
    Let $E:=\Ric_g - \frac{2\Lambda}{3}g$.
    By \cref{lem:eqn_in_conformal_coord}, for $i,j\in\{1,2\}$ we have
    \begin{equation*}
        E_{ij}=u^{-1}(\Hess_g u)_{ij} +\frac{\Lambda}{3}h_{ij}=A_{ij}+\frac{\Lambda}{3}h_{ij}=B_{ij}+\frac{1}{2}(K-\Lambda)h_{ij}+\frac{\Lambda}{3}h_{ij}=B_{ij}-\frac{e}{2}h_{ij}
    \end{equation*}
    and by \eqref{eqn:Ricci_expansion},
    \begin{equation*}
        E_{33}=-\tr A - \frac{2\Lambda}{3}=\frac{\Lambda}{3}-K=e,\quad E_{i3}=0
    \end{equation*}
    In matrix form, $\mathcal{W}=\text{diag}(\frac{e}{2}\mathrm{Id}_2-B,-e)$, which has eigenvalues $-e,\frac{e}{2}-b,\frac{e}{2}+b$.
\end{proof}
\begin{remark}
    This result was also observed in \cite[\S6]{Amb17}.
\end{remark}

\begin{proposition}\label{prop:e>0}
    $e>0$ on $D$.
\end{proposition}

\begin{proof}[Proof of \cref{prop:e>0}]
    We use the following identity, which is proved in \cref{app_sec:eigenvalue_equations}:
    \begin{equation}\label{eqn:equation_of_e}
        \Delta_h e + 3\langle L,de\rangle=4\Lambda e -3e^2 -4b^2
    \end{equation}
    Let $F:= a_U + a_V$. Then
    \begin{equation*}
        l=F + \log\sin x + \log\sin y,\quad L=dl=dF + \cot x dx + \cot ydy
    \end{equation*}
    so
    \begin{equation*}
        \langle L,de\rangle_{\gamma_{\mu}}=\langle dF,de\rangle_{\gamma_{\mu}} + \mu^{-2}\cot x \cdot e_x + \cot y \cdot e_y
    \end{equation*}
    Multiplying \eqref{eqn:equation_of_e} by the conformal factor $\exp(2a)$, we get
    \begin{equation}\label{eqn:e_equation_to_be_lift}
        \mu^{-2} (e_{xx} + 3 \cot x \cdot e_x) + (e_{yy} + 3\cot y \cdot e_y) + 3\langle dF,de\rangle_{\gamma_{\mu}}=\exp(2a)(4\Lambda e - 3e^2 -4b^2)
    \end{equation}
    The first two terms on the left-hand side form the Laplacian of $\mathcal{M}_{\mu}:=\mathbb{S}^4(\mu)\times\mathbb{S}^4(1)$ acting on functions of the two polar angles $x$ and $y$.
    By \cref{prop:conformal_coord}, the functions $a,a_U,a_V$ are even smooth, and so is $K=-\exp(-2a)\Delta_{\gamma_\mu}a$.
    Also $b^2=\frac{1}{2}|E|_g^2 -\frac{3}{4}e^2$ is even smooth, since $|E|_g^2$ is a smooth $SO(2)$-invariant function on $M$ which is even across the horizons by \cref{lem:horizon_collar}.
    We lift functions on $[0,\pi]$ to $\mathbb{S}^4$ by $f\mapsto\tilde{f}=f\circ\chi$, where $\chi$ is the polar angle.
    An even smooth function of $\chi$ is a smooth function of $\chi^2$ near $\chi=0$ and of $(\pi-\chi)^2$ near $\chi=\pi$, hence smooth near the poles of $\mathbb{S}^4$.
    Therefore all lifts are smooth on $\mathcal{M}_\mu$, and \eqref{eqn:e_equation_to_be_lift} lifts to the following elliptic equation for $\tilde{e}$, which holds on all of $\mathcal{M}_\mu$ by continuity:
    \begin{equation}\label{eqn:lifted_equation_of_tilde_e}
        \Delta_{g_{\mathcal{M}_\mu}}\tilde{e} + 3\langle d\tilde{F},d\tilde{e}\rangle_{g_{\mathcal{M}_\mu}}=\exp(2\tilde{a})(4\Lambda \tilde{e} - 3\tilde{e}^2-4\tilde{b}^2)
    \end{equation}
    Since $\mathcal{M}_{\mu}$ is compact, $\tilde{e}$ attains its minimum $\tilde{e}_m$ at some point $x_m$, where \eqref{eqn:lifted_equation_of_tilde_e} gives
    \begin{equation*}
        0\leq \exp(2\tilde{a})(4\Lambda \tilde{e}_m - 3\tilde{e}_m^2-4\tilde{b}^2)\leq 4\Lambda \exp(2\tilde{a})\tilde{e}_m
    \end{equation*}
    so $\tilde{e}\geq0$.
    Moreover, \eqref{eqn:lifted_equation_of_tilde_e} reads $(\Delta_{g_{\mathcal{M}_\mu}}+3\langle d\tilde{F},d\,\cdot\,\rangle-4\Lambda \exp(2\tilde{a}))\tilde{e}=-\exp(2\tilde{a})(3\tilde{e}^2+4\tilde{b}^2)\leq 0$, and the zeroth-order coefficient of this operator is negative.
    Hence, if $\tilde{e}_m=0$, the strong maximum principle \cite[Theorem~3.5]{GT} gives $\tilde{e}\equiv0$, so $K\equiv\frac{\Lambda}{3}$, and \eqref{eqn:curvature_integral_0} yields
    \begin{equation*}
        0=\int_{D}K dA_h=\frac{\Lambda}{3}\text{Area}_h(D)>0
    \end{equation*}
    a contradiction.
    Therefore $\tilde{e}>0$ everywhere.
\end{proof}
\begin{remark}
    For the corresponding equation and positivity argument in the closed toric setting, see Li and Sun \cite[(7.11) and Proposition~7.8]{LS26}.
\end{remark}

\begin{lemma}\label{lem:boundary_Q_D}
    $Q_D:=\frac{4b^2}{9e^2}$ is $1$ on $\partial D$.
    Moreover, on every side of $D$ the spectrum of $E=\Ric_g-\frac{2\Lambda}{3}g$ is $(e,e,-2e)$, and the eigenline of $-2e$ is spanned by $\partial_x$: it is the normal direction on the horizons and the tangent direction of the axes.
\end{lemma}
\begin{proof}
    By \cref{prop:e>0}, $Q_D$ is well defined.
    On the horizons, \eqref{eqn:ric_horizon} shows that $E=\Ric_g-\frac{2\Lambda}{3}g$ is scalar on $TH_j$ and has $\partial_{\rho_j}$ as an eigenvector.
    In the conformal coordinates, $TH_j$ is the $y$--$\phi$ subspace, and the $\phi$ direction is an eigendirection of $E$ with eigenvalue $e$.
    Hence the eigenspace of $e$ is exactly two-dimensional (it cannot be three-dimensional, since otherwise $e=0$), and $\tr E=R_g-2\Lambda=0$ gives the eigenvalue $-2e$ on $\partial_{\rho_j}$, i.e.\ on $\partial_x$.
    Combining with \cref{lem:eigenvalue_of_w} shows $-2e = -\frac{e}{2} \pm b$, hence $b=\frac{3}{2}e$ and $Q_D=1$ since $b\geq 0$.

    The argument on the axes is similar.
    At a point $p$ of an open axis, the isotropy group $SO(2)$ fixes $p$ and acts on $T_pM$ by rotations of the normal plane $\mathcal{N}_p$, fixing the axis tangent.
    Since $E = \Ric_g-\frac{2\Lambda}{3}g$ is invariant under isometries, $E_p$ commutes with these rotations; hence $E_p$ preserves the axis tangent and $\mathcal{N}_p$, and its restriction to $\mathcal{N}_p$, being symmetric and commuting with all rotations, is of the form $c\,\mathrm{Id}_2$.
    So $E$ is scalar on $\mathcal{N}_p$, which is the $y$--$\phi$ subspace.
    For points in $M_{reg}$, we have identity $EJ = eJ^{\flat}$, fix $v$ unit vector in $\mathcal{N}_p$ consider 
    \begin{equation*}
        E_p(\nabla_v J)=\lim_{t\to 0+}\frac{EJ(\exp_p(tv))}{t} = \lim_{t\to 0+}\frac{eJ^{\flat}(\exp_p(tv))}{t}=e(p)(\nabla_v J)^{\flat}
    \end{equation*}
    $\nabla J$ is an isometry on $\mathcal{N}_p$ So $E|_{\mathcal{N}_p}=e(p)Id$ since we find an eigenvector $\nabla_v J$, then the eigenvalue $-2e$ on the axis tangent $\partial_x$.
    As before, $Q_D=1$.
    At the four corners the statement follows by continuity, since $e$ and $b^2$ are continuous on $D$.
\end{proof}

\begin{proposition}\label{prop:interior_eigenvalue_comparison}
    $Q_D\leq 1$ in $D$.
\end{proposition}

The proof uses the following identities for the eigenvalues of the self-dual Weyl tensor.

\begin{lemma}\label{lem:weyl_eigenvalue_identity}
Let $(N^4,G)$ be an oriented Einstein manifold with $\Ric=\Lambda G$, so that
$\delta W^+=0$.
Locally on the open set where $W^+$ has simple eigenvalues
$\lambda_1<\lambda_2<\lambda_3$, there are vector fields $X,Y,Z$ such that
\begin{align}
 \Delta\lambda_1&=2\Lambda\lambda_1-6\lambda_1^2+2\textstyle\sum_k\lambda_k^2
   -2(\lambda_2-\lambda_1)|X|^2-2(\lambda_3-\lambda_1)|Z|^2,\notag\\
 \Delta\lambda_2&=2\Lambda\lambda_2-6\lambda_2^2+2\textstyle\sum_k\lambda_k^2
   +2(\lambda_2-\lambda_1)|X|^2-2(\lambda_3-\lambda_2)|Y|^2,\label{eqn:weyl_eigenvalue_identity1}\\
 \nabla\lambda_1&=(\lambda_2-\lambda_1)X+(\lambda_3-\lambda_1)Z,\qquad
 \nabla\lambda_2=(\lambda_1-\lambda_2)X+(\lambda_3-\lambda_2)Y .\label{eqn:weyl_eigenvalue_identity2}
\end{align}
\end{lemma}
These local identities are stated in \cite[\S2, Step~1]{Wu21}, where they are attributed to Derdzi\'nski \cite{Der83}; there the eigenforms have length $\sqrt2$, and the Laplacian identities take the equivalent form $\Delta\lambda_1=\frac{R_G}{2}\lambda_1-2\lambda_1^2-4\lambda_2\lambda_3-\cdots$ (use $\lambda_1+\lambda_2+\lambda_3=0$ and $R_G=4\Lambda$).
This form is the original equation in Wu's paper.

\begin{proof}[Proof of \cref{prop:interior_eigenvalue_comparison}]
    Let $\vartheta:=\frac{b}{e}-\frac{1}{2}$.
    It is continuous on $D$ since $e>0$ by \cref{prop:e>0}, and $\vartheta=1$ on $\partial D$ by \cref{lem:boundary_Q_D}; note that $Q_D>1$ if and only if $\vartheta>1$.
    If $Q_D>1$ somewhere in $D^\circ$, then by compactness $\vartheta$ attains a maximum $>1$ at some interior point $x_M$.
    At $x_M$ the three eigenvalues $\lambda_1 = -\vartheta e<\lambda_2=-e<\lambda_3=(\vartheta+1)e$ are distinct.
    Let $\tilde{x}_M\in \mathcal{X}_{reg}$ be a point over $x_M$; then $\vartheta$, viewed as a function on $\mathcal{X}_{reg}$, attains a local maximum at $\tilde{x}_M$.
    There we have $\nabla \lambda_1=-\nabla\vartheta\cdot e -\vartheta \nabla e=\vartheta \nabla \lambda_2$ and $\Delta_G \vartheta\leq 0$.
    By \eqref{eqn:weyl_eigenvalue_identity1} and \eqref{eqn:weyl_eigenvalue_identity2}, at $\tilde{x}_M$ we obtain
    \begin{align}
        (\vartheta^2 +2\vartheta)Y&=(\vartheta^2 - 1)X + (2\vartheta +1)Z\label{eqn:weyl_eigenvalue_identity3}\\
        \sum_k \lambda_k^2 &=e^2 (\vartheta^2 + 1 + (\vartheta + 1)^2)=2(\vartheta^2 + \vartheta+1)e^2\notag\\
        \Delta_G \lambda_1 -\vartheta\Delta_G \lambda_2&=-e^2(4\vartheta^3 +6\vartheta^2-6\vartheta-4) -2e(\vartheta^2-1)|X|^2-2e(2\vartheta + 1)|Z|^2+2e(\vartheta^2+2\vartheta)|Y|^2\notag\\
        &=-2e^2(\vartheta-1)(\vartheta + 2)(2\vartheta+1)-\frac{2(\vartheta+1)(\vartheta-1)(2\vartheta +1)e}{\vartheta(\vartheta+2)}|X-Z|^2\label{eqn:weyl_eigenvalue_identity4}
    \end{align}
    In the last line of \eqref{eqn:weyl_eigenvalue_identity4} we used \eqref{eqn:weyl_eigenvalue_identity3} to express $Y$ as a linear combination of $X$ and $Z$.
    On the other hand, at a critical point of $\vartheta$ we have
    \begin{equation}\label{eqn:weyl_eigenvalue_identity5}
        \Delta_G \lambda_1 - \vartheta\Delta_G \lambda_2=\lambda_2 \Delta_G \vartheta
    \end{equation}
    Combining \eqref{eqn:weyl_eigenvalue_identity4} and \eqref{eqn:weyl_eigenvalue_identity5} with $\lambda_2=-e$, we get at $\tilde{x}_M$
    \begin{equation*}
        \Delta_G \vartheta = 2e(\vartheta-1)(\vartheta + 2)(2\vartheta+1) + \frac{2(\vartheta+1)(\vartheta-1)(2\vartheta +1)}{\vartheta(\vartheta+2)}|X-Z|^2 >0
    \end{equation*}
    since $\vartheta>1$, which contradicts $\Delta_G\vartheta\leq0$ at the maximum.
\end{proof}

\begin{proposition}\label{prop:spectrum_form}
    $\mathcal{W}$ has eigenvalues $(-e,-e,2e)$ everywhere.
\end{proposition}
\begin{proof}
    The key is the following identity, proved in \cref{app_sec:eigenvalue_equations}:
    \begin{equation}\label{eqn:weighted_Q_identity}
        K-\frac{1}{3}\Delta_h \log e = (Q_D-1)(\Lambda + \frac{3}{4}|L|^2)
    \end{equation}
This is the static, diagonal analogue of the curvature identities in \cite[\S3.3, (16)--(17)]{BL26} and \cite[(7.16)]{LS26}.
By \cref{prop:conformal_coord},
\begin{equation*}
    \int_{D^\circ}KdA_h = 0,
\end{equation*}
and
\begin{equation*}
    \int_{D^\circ}\Delta_h \log e\, dA_h=\frac{1}{4}\int_{\mathbb{T}^2}\Delta_{\tilde{h}}\log\tilde{e}\, dA_{\tilde{h}}=0
\end{equation*}
    where $\tilde{h},\tilde{e}$ are the reflected data on the torus $\mathbb{T}^2$; here $\log\tilde e$ is smooth on $\mathbb{T}^2$ because $e>0$ by \cref{prop:e>0}.
    Hence the left-hand side of \eqref{eqn:weighted_Q_identity} integrates to $0$.
    Since the left-hand side is smooth on $D$, so is the right-hand side, which is therefore integrable.
    Moreover, $\Lambda + \frac{3}{4}|L|^2\geq\Lambda>0$, and $Q_D-1\leq 0$ by \cref{prop:interior_eigenvalue_comparison}.
    Therefore
    \begin{equation*}
        0 = \int_{D^\circ}K-\frac{1}{3}\Delta_h \log e \ dA_h=\int_{D^\circ}(Q_D-1)(\Lambda + \frac{3}{4}|L|^2)dA_h\leq 0 
    \end{equation*}
    so equality holds, and $Q_D=1$ everywhere.
\end{proof}

\section{Proof of \texorpdfstring{\cref{thm:main}}{Theorem A}}\label{sec:main_proof}
\begin{proposition}\label{prop:separation_metric}
    Let $t:=\mu x,\ H:=\exp(-a)$.
    There are $k_0>0,\ \alpha,\beta\in\mathbb{R}$ and smooth functions $P(t)$ on $[0,\mu\pi]$ and $Q(y)$ on $[0,\pi]$, positive on the open intervals, such that on $\mathcal{X}_{reg}$
    \begin{equation}
        e=k_0H^3,\quad G=H^{-2}g_0,\quad g_0 = (dt^2 + P(t)^2d\tau^2) + (dy^2 + Q(y)^2 d\phi^2)
    \end{equation}
    and the conformal factor $H$ separates as
    \begin{equation}
        H=p_0(t) + q_0(y),\quad p_0' =\alpha P,\quad q_0'=\beta Q
    \end{equation}
    where $p_0,q_0$ are unique up to $(p_0,q_0)\mapsto(p_0+c,q_0-c)$.
    The Gauss curvatures $K_1=-\frac{P''}{P}$ and $K_2=-\frac{Q''}{Q}$ of the surfaces $(dt^2 + P^2d\tau^2)$ and $(dy^2 + Q^2 d\phi^2)$ satisfy
    \begin{equation}\label{eqn:k1+k2=6kh}
        K_1 + K_2 = 6k_0 H
    \end{equation}
    Moreover, the following boundary conditions hold:
    \begin{align}
        P(0)=P(\mu\pi)=0,\quad P'(0)=\kappa_L,\quad P'(\mu\pi)=-\kappa_R,\\
        Q(0)=Q(\pi)=0,\quad Q'(0)=1,\quad Q'(\pi)=-1.\label{eqn:BC_of_Q}
    \end{align}
\end{proposition}

\begin{proof}
    By \eqref{eqn:weighted_Q_identity} and \cref{prop:spectrum_form},
    \begin{equation}
        0=K-\frac{1}{3}\Delta_h \log e = -\exp(-2a)\Delta_{\gamma_\mu}a-\frac{1}{3}\exp(-2a)\Delta_{\gamma_\mu}\log e = -\exp(-2a)\Delta_{\gamma_\mu}(a+\frac{1}{3}\log e)
    \end{equation}
    Hence $\Theta:=a + \frac{1}{3}\log e$ is constant: its reflection $\tilde{\Theta}$ to $\mathbb{T}^2$ is harmonic, so $\int_{\mathbb{T}^2}|d\tilde{\Theta}|^2dA_{\tilde{\gamma}_{\mu}}=-\int_{\mathbb{T}^2}\tilde{\Theta}\Delta_{\tilde{\gamma}_\mu}\tilde{\Theta}dA_{\tilde{\gamma}_\mu}=0$.
    Thus $k_0:=\exp(3\Theta)$ satisfies $e=k_0H^3$.

    On $\mathcal{X}_{reg}$ the metric $G$ is Einstein, so the second Bianchi identity gives $\delta W=0$, hence $\delta\mathcal{W}=0$; by \cref{prop:spectrum_form}, $\mathcal{W}$ has at most two eigenvalues.
    Derdzi\'nski's theorem \cite[Proposition~5(i) and (42)]{Der83} then shows that $(24|\mathcal{W}|^2)^{\frac{1}{3}}G=144^{\frac{1}{3}}e^{\frac{2}{3}}G$ is locally K\"ahler, with K\"ahler form equal to $(24|\mathcal{W}|^2)^{\frac{1}{3}}$ times an eigenform of norm $\sqrt{2}$ for the simple eigenvalue.
    Let $\hat{G}:=e^{\frac{2}{3}}G$.
    It is still locally K\"ahler, since rescaling by a constant does not change the Levi-Civita connection.
    Let $\hat{J}$ be the local parallel orthogonal complex structure and $\hat{\omega}$ the K\"ahler form of $\hat G$, which is $\pm e^{\frac{2}{3}}$ times the eigenform of norm $\sqrt{2}$.

    Recall from the proof of \cref{lem:eigenvalue_of_w} that the $\phi$ direction is an eigendirection of $E$ with eigenvalue $e$, so the eigendirection of $-2e$ is horizontal, i.e.\ it lies in the $x$--$y$ plane.
    Let $N$ be the horizontal unit eigenvector with eigenvalue $-2e$.
    The corresponding eigenform of $\mathcal{W}$ is $N^iv_i=\frac{1}{\sqrt{2}}(\theta^0\wedge N^{\flat} + N'^{\flat}\wedge \theta^3)$, where $N'$ is a horizontal unit vector orthogonal to $N$.
    Derdzi\'nski's theorem therefore gives
    \begin{equation}
        \hat{\omega}=\pm\bigl(\hat{\theta}^0 \wedge\hat{\theta}^{N} + \hat{\theta}^{N'}\wedge\hat{\theta}^3\bigr)
    \end{equation}
    where $\hat{\theta}=e^{\frac{1}{3}}\theta$ is the corresponding orthonormal coframe for $\hat{G}$. Let $\hat{T}:=e^{-\frac{1}{3}}U^{-1}\partial_{\tau}$ be the unit time vector and $\hat{N}:=e^{-\frac{1}{3}}N$ the unit eigenvector for $\hat{G}$. Then $\hat{J}\hat{T}=\pm\hat{N}$.
    We have
    \begin{equation*}
        \hat{G} = \hat{h} + (e^{\frac{1}{3}}U)^2 d\tau^2 + (e^{\frac{1}{3}}V)^2 d\phi^2
    \end{equation*}
    where $\hat{h}=e^{\frac{2}{3}}h=k_0^{\frac{2}{3}}(dt^2 + dy^2)$ is flat. Hence, for every horizontal vector $Z$,
    \begin{equation*}
        \hat{\nabla}_Z \hat{T}=\Bigl(-\frac{Z\hat U}{\hat U^2}+\hat U^{-1} Z^{i}\hat{\Gamma}_{i\tau}^{\tau}\Bigr)\partial_\tau=0
    \end{equation*}
    where $\hat U:=e^{\frac{1}{3}}U$. Since $\hat J$ is parallel,
    \begin{equation*}
        0=\hat{J}\hat{\nabla}_Z \hat{T}=\hat{\nabla}_Z \hat{N}
    \end{equation*}
    so $\hat{N}$ is parallel in horizontal directions. The eigenline $\mathbb{R}N$ is determined by $E$, hence independent of $\tau,\phi$, and descends to $D^\circ$; since $\hat{h}$ is flat with $\partial_t,\partial_y$ parallel, it has constant direction in the $(t,y)$ coordinates on the connected set $D^\circ$. The projector $(e\,\mathrm{Id}-E)/(3e)$ onto this line is continuous up to $\partial D$, and by \cref{lem:boundary_Q_D} its image on $\partial D$ is $\mathbb{R}\partial_x$. So we have $N=\exp(-a)\partial_t, N'=\exp(-a)\partial_y$ everywhere, up to sign.

    The K\"ahler form is then $\hat{\omega}=k_0^{\frac{2}{3}}H(U\ d\tau\wedge dt \ +\ V \ dy\wedge d\phi)$, and $d\hat{\omega}=0$ gives $\partial_y (HU) =0$ and $\partial_t (HV)=0$. Thus $P:=HU$ depends only on $t$ and $Q:=HV$ depends only on $y$, and $G=H^{-2}g_0$. The boundary conditions follow directly from \cref{prop:conformal_coord}.

    By the conformal change formula for the Ricci tensor (see \cite[Theorem~1.159(d), p.~59]{Bes87}), for $G=H^{-2}g_0$ we have
    \begin{equation}
        \Ric_{G}=\Ric_{g_0} + 2H^{-1}\Hess_{g_0}H + (H^{-1}\Delta_{g_0}H - 3H^{-2}|dH|_{g_0}^2)g_0
    \end{equation}
    The $ty$ component gives $(\Hess_{g_0}H)_{ty}=0$, i.e.\ $H_{ty}=0$, so the variables separate: $H=p_0(t) + q_0(y)$. Since $g_0$ is a product metric and both $\Ric_G$ and $\Ric_{g_0}$ are scalar multiples of $g_0$ on the $t$--$\tau$ block and on the $y$--$\phi$ block, $\Hess_{g_0}H$ is a multiple of the block metric on each block, with possibly different factors $c_1,c_2$. On the $t$--$\tau$ block this reads $\mathrm{diag}(p_0'',PP'p_0 ')=c_1\,\mathrm{diag}(1,P^2)$, hence $(\frac{p_0 '}{P})'=0$, i.e.\ $p_0 ' =\alpha P$. Similarly, the $y$--$\phi$ block gives $q_0' = \beta Q$.

    Finally, we prove \eqref{eqn:k1+k2=6kh} using the conformal transformation of the Weyl tensor. Let $W_{g_0}$ be the Weyl tensor of $g_0$ and $\mathcal{W}_{g_0}$ the corresponding operator. Since the Hodge star on $2$-forms is conformally invariant in dimension four, $\mathcal{V}_\pm$ are the same for $g_0$ and $G$. Since $g_0$ is a product metric, let $dA_1$ and $dA_2$ be the area forms of the $(t,\tau)$ and $(y,\phi)$ factors, oriented so that $dA_1 + dA_2$ is $*$-invariant; then $\mathcal{R}_{g_0}dA_i = K_i dA_i$, and $\mathcal{R}_{g_0}$ vanishes on the mixed $2$-forms. Hence the projection of $\mathcal{R}_{g_0}(dA_1 + dA_2)$ to $\mathcal{V}_+$ is $\frac{K_1 + K_2}{2}(dA_1 + dA_2)$, and the compression of $\mathcal{R}_{g_0}$ to $\mathcal{V}_+$ is $\mathrm{diag}(\frac{K_1 + K_2}{2},0,0)$. The Weyl operator is its trace-free part, so $\mathcal{W}_{g_0}=\frac{K_1 + K_2}{6}\mathrm{diag}(2,-1,-1)$, and under the conformal change $\mathcal{W}_{G}=H^2 \frac{K_1 + K_2}{6}\mathrm{diag}(2,-1,-1)$. On the other hand, the eigenvalues of $\mathcal{W}_G$ are $(2e,-e,-e)$ with $e>0$. This forces $K_1+K_2>0$ and $H^2\frac{K_1 + K_2}{6} = e = k_0H^3$, which is \eqref{eqn:k1+k2=6kh}.
\end{proof}

\begin{remark}
    A similar global conformal K\"ahler argument appears in the proof of \cite[Theorem~7.1]{LS26}.
    For the separation of the conformal factor $H$ on a conformally Einstein product, see also K\"uhnel and Rademacher \cite[proof of Theorem~3.2]{KR16}.
\end{remark}

\begin{proof}[Proof of \cref{thm:main}]
    Differentiating \eqref{eqn:k1+k2=6kh} in $y$ for fixed $t$, we get
    \begin{equation}
        K_2'=6k_0 q_0'=6k_0\beta Q
    \end{equation}
    Fixing $t$, \eqref{eqn:k1+k2=6kh} gives $K_2(y)=6k_0(p_0(t)+q_0(y))-K_1(t)$, so $K_2$ is bounded on $[0,\pi]$ and $[K_2Q^2]_0^\pi=0$. Integrating $K_2 QQ'$ in two ways, we get
    \begin{align}
        \int_0^\pi K_2QQ'dy&=-\int_0^\pi Q''Q' dy = -\frac{1}{2}(Q'(\pi)^2 - Q'(0)^2)=0\\
        \int_0^\pi K_2QQ'dy&=-\frac{1}{2}\int_0^\pi K_2 'Q^2 dy=-3k_0\beta\int_0^\pi Q^3 dy
    \end{align}
    Since $Q>0$ on $(0,\pi)$ and $k_0>0$, this gives $\beta=0$. Hence $K_2' = q_0'=0$, so $H=H(t)$ and $Q'' + K_2 Q=0$ with $K_2$ constant. Since $Q(0)=0$, $Q'(0)=1$, $Q>0$ on $(0,\pi)$ and $Q(\pi)=0$, the constant $K_2$ must be positive with first positive zero $\pi/\sqrt{K_2}=\pi$, so $K_2=1$ and $Q=\sin y$. Hence
    \begin{equation*}
        G=H(t)^{-2}(dt^2 + P(t)^2d\tau^2 + dy^2 + \sin^2 y d\phi^2)
    \end{equation*}
    Consequently $g=H^{-2}(dt^2+dy^2+\sin^2y\,d\phi^2)$ with $H=H(t)$, and $u=P/H$ depends only on $t$. We change coordinate $r=\exp(t)$, then the metric becomes
    \begin{equation*}
        g=\frac{1}{r^2 H(\log r)^2}(dr^2 + r^2 \gamma_{\mathbb{S}^2})
    \end{equation*}
    Thus $g$ is locally conformally flat on $M_{reg}$.
    Its Cotton tensor vanishes on $M_{reg}$ and hence, by smoothness, on all of $M$.
    Taking the trace in \eqref{eqn:static} gives $R_g=2\Lambda>0$ in the interior, and hence everywhere by continuity.
    By smoothness of the Cotton tensor, it vanishes on the entire $M$.
    By the classification of Kobayashi and Lafontaine \cite{Kob82,Laf83} (see \cite[Theorem~1]{Amb17}), the triple is covered, up to normalization, by the round hemisphere,the Nariai triple or an SdS triple.
    The covering is trivial since $M$ is simply connected.
    Its two boundary components exclude the hemisphere.
    Fixing $\Lambda$ fixes the metric scale, leaving only the freedom to rescale $u$ by a positive constant.
\end{proof}

\appendix

\section{Collar Coordinates and the Equations in Conformal Coordinates} \label{app_sec:collar}

\begin{lemma}\label{lem:collar_coord}
    Let $\nu_j$ be the inward unit normal vector field along a horizon $H_j$, which is invariant under the rotation, and define
    \begin{equation*}
        \Psi_j(\rho,y)=\exp_y(\rho\nu_j(y)),\ y\in H_j,\ \rho>0
    \end{equation*}
    Then there is $\rho_0 > 0$ such that $\Psi_j$ is a diffeomorphism from $[0,\rho_0)\times H_j$ onto a neighborhood $\mathcal{C}_j$ of $H_j$ in $M$. In these coordinates, with $\{y^A\}_{A=1,2}$ local coordinates on $H_j$, we have $g=d\rho^2 + \sigma_{AB}dy^A dy^B$ and $d(\Psi_j(\rho,y),H_j)=\rho$.
\end{lemma}
\begin{proof}
        We extend $g$ smoothly across $H_j$, so that $\Psi_j$ is defined for small $\rho$ of both signs. For fixed $y\in H_j$, the differential $d\Psi_j |_{(0,y)}$ is invertible, so by the inverse function theorem there is a neighborhood $[0,\rho_y)\times\mathcal{O}_y$ of $(0,y)$ on which $\Psi_j$ is a diffeomorphism. Since $H_j\cong \mathbb{S}^2$ is compact, finitely many of the $\mathcal{O}_{y}$ cover $H_j$, hence there is $\rho_1>0$ such that $\Psi_j$ is a local diffeomorphism on $[0,\rho_1)\times H_j$.

        We claim that there is $\rho_0>0$ such that $\Psi_j$ is injective on $[0,\rho_0)\times H_j$. Otherwise there are two sequences $\rho_1^{(n)},\rho_2^{(n)}\searrow 0$ and points $y_1^{(n)}\neq y_2^{(n)}$ in $H_j$ such that $\Psi_j(\rho_1^{(n)},y_1^{(n)})=\Psi_j(\rho_2^{(n)},y_2^{(n)})$. By compactness of $H_j$, after passing to a subsequence we may assume $y_1^{(n)}\to y_1^*$ and $y_2^{(n)}\to y_2^*$. By continuity of $\Psi_j$, $y_1^* = y_2^*$, which contradicts the fact that $\Psi_j$ is a local diffeomorphism near $(0,y_1^*)$.

        The orthogonality follows from the Gauss lemma: along the geodesic $\rho\mapsto \Psi_j(\rho,y)$, using $\nabla_{\partial_\rho}\partial_{\rho}=0$ and $[\partial_\rho,\partial_{y^A}]=0$, we have
        \begin{align*}
  \partial_\rho\, g(\partial_\rho, \partial_{y^A})
  &= g(\nabla_{\partial_\rho}\partial_\rho, \partial_{y^A}) + g(\partial_\rho, \nabla_{\partial_\rho}\partial_{y^A}) \nonumber\\
  &= g(\partial_\rho, \nabla_{\partial_{y^A}}\partial_\rho)
   = \frac{1}{2}\, \partial_{y^A}\bigl(g(\partial_\rho, \partial_\rho)\bigr) = 0
\end{align*}
since
\begin{equation*}
    g(\partial_\rho, \partial_\rho)\bigl(\Psi_j(\rho, y)\bigr) = g(\partial_\rho, \partial_\rho)(y) = g(\nu, \nu) = 1
\end{equation*}
Since $g_{\rho A}=0$ on $H_j$, it follows that $g_{\rho A}=0$ everywhere, and $g=d\rho^2 + \sigma_{AB} dy^A dy^B$.

For the distance, let $\gamma:s\in[0,1]\mapsto\Psi_j(\rho(s),y(s))$ be a path connecting $H_j$ and $\Psi_j(\rho,y)$. Then
\begin{equation*}
    \mathrm{length}(\gamma) = \int_0^1 \sqrt{|\rho'(s)|^2 + \sigma\bigl(y'(s), y'(s)\bigr)}\, ds 
  \geq \left|\int_0^1 \rho'(s)\, ds\right| = \rho
\end{equation*}
A path from $H_j$ to $\Psi_j(\rho,y)$ that leaves $\mathcal{C}_j$ has length at least $\rho_0>\rho$, and the normal geodesic has length $\rho$, so $d(\Psi_j(\rho,y),H_j)=\rho$.

\end{proof}

\begin{proof}[Proof of \cref{lem:horizon_collar}]
    In collar coordinates, let $\sigma_{\rho}:=\sigma(\rho,-)$ denote the induced metric on the level sets of $\rho$, and let
    \begin{equation*}
        \Pi:=\frac{1}{2}\partial_{\rho}\sigma_{\rho}
    \end{equation*}
    be their second fundamental form. Writing $\dot{(-)}$ for $\partial_{\rho}$, we have
    \begin{align}
        (\tr\Pi)=\sigma_{\rho}^{ij}\Pi_{ij}
        &=\frac{1}{2}\bigl( \sigma_\rho^{11}\dot{\sigma_{\rho11}} + \sigma_\rho^{22}\dot{\sigma_{\rho22}} + 2\sigma_\rho^{12}\dot{\sigma_{\rho12}} \bigr)\notag\\
        &=\frac{1}{2|\sigma_\rho|}\bigl( \sigma_{\rho22}\dot{\sigma_{\rho11}} + \sigma_{\rho11}\dot{\sigma_{\rho22}} - 2\sigma_{\rho12}\dot{\sigma_{\rho12}}\bigr)=\frac{(\sqrt{|\sigma_{\rho}|})_{\rho}}{\sqrt{|\sigma_{\rho}|}}\label{eqn:horizon_collar1}
    \end{align}
    \begin{align}
        \Delta_g u&=\frac{1}{\sqrt{|g|}}\partial_a (\sqrt{|g|} g^{ab} \partial_b u)\notag\\
        &=\frac{1}{\sqrt{|\sigma_{\rho}|}}\partial_\rho(\sqrt{|\sigma_{\rho}|} \partial_{\rho}u) + \frac{1}{\sqrt{|\sigma_{\rho}|}}\partial_i( \sqrt{|\sigma_{\rho}|} \sigma_{\rho}^{ij}\partial_j u)\notag\\
        &=u_{\rho\rho} + \frac{(\sqrt{|\sigma_{\rho}|})_{\rho}}{\sqrt{|\sigma_{\rho}|}} u_{\rho}+\Delta_{\sigma_{\rho}}u\notag\\
        &=u_{\rho\rho} + (\tr\Pi) u_{\rho}+\Delta_{\sigma_{\rho}} u
    \end{align}
    so the second equation in \eqref{eqn:static} becomes
    \begin{equation}\label{eqn:horizon_collar2}
        u_{\rho\rho}=-(\tr\Pi) u_\rho -\Delta_{\sigma_\rho} u -\Lambda u
    \end{equation}
    For the first equation in \eqref{eqn:static}, the tangential components are
    \begin{align}
        \Hess(u)_{ij}&=u_{ij}-\Gamma(g)_{ij}^{\alpha} u_{\alpha}=u_{ij}-\Gamma(\sigma_{\rho})_{ij}^{k} u_{k}-\Gamma(g)_{ij}^{\rho} u_{\rho}=(\Hess_{\sigma_{\rho}}(u) + u_{\rho}\Pi )_{ij}\notag\\
        \Ric(g)_{ij}&=\Ric(\sigma_{\rho})_{ij} - \partial_{\rho} \Pi_{ij} - (\tr\Pi) \Pi_{ij} +2 \Pi_{ik}\sigma_{\rho}^{kl}\Pi_{lj}\label{eqn:horizon_collar6}
    \end{align}
    and combining them with \eqref{eqn:static} we get
    \begin{equation}\label{eqn:horizon_collar3}
        \partial_{\rho}(u\Pi)=u(\Ric(\sigma_\rho) - (\tr\Pi) \Pi + 2 \Pi^2 -\Lambda \sigma_\rho) - \Hess_{\sigma_{\rho}}(u)
    \end{equation}
    with initial values
    \begin{equation*}
        \sigma(0,-)=\sigma_0,\ u(0)=0,\ \dot{u}(0)=\kappa_j .
    \end{equation*}
    We expand $\sigma_\rho,\Pi,u$ in Taylor series in $\rho$:
    \begin{equation}\label{eqn:horizon_collar4}
        \sigma_\rho \sim \sum_k (\sigma_\rho)_k \rho^k,\quad \Pi\sim\sum_k \Pi_k \rho^k, \quad u\sim \sum_k u_k \rho^k
    \end{equation}
    We prove by induction on $n$ that the parity conditions
    \begin{equation}\label{eqn:horizon_collar5}
        u_{\text{even}}=0,\ (\sigma_{\rho})_{\text{odd}}=0,\ \Pi_{\text{even}}=0
    \end{equation}
    hold for the coefficients $(\sigma_{\rho})_{\leq n },\Pi_{\leq n-1},u_{\leq n+1}$. For $n=0$ (where no coefficient of $\Pi$ is involved) this follows from the initial values above.
    
    Suppose the claim holds for $n$. If $n$ is odd, all three
    conditions hold automatically. We assume $n$ is even. To pass to $n+1$, we compare the coefficients of $\rho^n$ in \eqref{eqn:horizon_collar2} and \eqref{eqn:horizon_collar3}. The coefficient of $\Pi_n$ in the $\rho^n$ term of the left-hand side of \eqref{eqn:horizon_collar3} is $(n+1)\kappa_j\neq0$, so $\Pi_n$ is determined by lower-order terms. We show that $u_{n+2}=0$ when $n$ is even; the other parity statements follow from the same mod $2$ bookkeeping. The coefficient of $\rho^n$ in \eqref{eqn:horizon_collar2} gives, schematically,
    \begin{equation*}
        (n+1)(n+2)u_{n+2}=\sum_{a+b+k=n}c\, \sigma_{a}\Pi_b u_{k+1} +\sum_{a+b=n} c\, \sigma_a \nabla^2 u_{b}+\sum_{a+b+k=n}c\, \sigma_a \Gamma_b \nabla u_k  - \Lambda u_n ,
    \end{equation*}
    where $c$ denotes constants depending only on the indices, and $\sigma_a$ stands for the coefficients of $\sigma_\rho$ and of its inverse.
    For even $n$, the induction hypothesis implies that the right-hand side vanishes except $-\kappa_j\tr_{\sigma_0}\Pi_n$. For instance,
    \begin{equation*}
        \sum_{a+b=n} c \sigma_a \nabla^2 u_{b} = \sum c \sigma_{\text{even}}\underbrace{\nabla^2 u_{\text{even}}}_{0} + \sum c \underbrace{\sigma_{\text{odd}}}_{0}\nabla^2 u_{\text{odd}} = 0
    \end{equation*}
    and the other terms are treated in the same way.

    As for $\Pi_n$, consider the coefficient of $\rho^n$ in \eqref{eqn:horizon_collar3}, similar mod 2 arithmetic arguments yields $\Pi_n=0$ and $\sigma_{n+1}=0$.
    Previous analysis yields $u_{n+2}=0$, then we conclude the induction.

    As a result, the expansion of $\sigma_{\rho}$ has no odd terms and that of $u$ has no even terms. Hence the even extensions of $\sigma_\rho$ and $u/\rho$ are smooth, and an even smooth function of $\rho$ is a smooth function of $\rho^2$, with smooth dependence on the point of $H_j$; this gives \eqref{eqn:collar_form}.

    Next, the coefficient of $\rho^1$ in \eqref{eqn:horizon_collar3} gives
    \begin{equation*}
        2\kappa_j \Pi_1=\kappa_j(\Ric(\sigma_0)-\Lambda \sigma_0) - 0
    \end{equation*}
    where the last term vanishes since $u_1=\kappa_j$ is constant on $H_j$.
    Setting $\rho=0$ in \eqref{eqn:horizon_collar6}, we get
    \begin{equation*}
        \Ric(g)_{ij}|_{TH}=\Ric(\sigma_0)_{ij} - \Pi_1 .
    \end{equation*}
    Together with $\Ric(\sigma_0)=K_j\sigma_0$, these give the first identity in \eqref{eqn:ric_horizon}. The second identity follows from the Codazzi equation, since $H_j$ is totally geodesic ($\Pi_0=0$).
\end{proof}

\begin{proof}[Proof of \cref{lem:eqn_in_conformal_coord}]
    \begin{align*}
        \Gamma_{xx}^{x}=a_x,\quad\Gamma_{yy}^{y}=a_y,\quad\Gamma_{xx}^{y}=-\mu^2 a_y,\quad\Gamma_{yy}^{x}=-\mu^{-2} a_x,\quad\Gamma_{xy}^{x}=a_y,\quad\Gamma_{xy}^{y}=a_x\\
        \Gamma_{x\phi}^{\phi}=\frac{V_x}{V},\quad\Gamma_{y\phi}^{\phi}=\frac{V_y}{V},\quad\Gamma_{\phi\phi}^{x}=-\mu^{-2}\exp(-2a)VV_x,\quad\Gamma_{\phi\phi}^{y}=-\exp(-2a)VV_y
    \end{align*}
    Hence the components of the Hessian and the Laplacian of $U$ are
    \begin{align*}
        (\Hess_gU)_{ij}=(\Hess_hU)_{ij},\quad (\Hess_gU)_{\phi\phi}=V\langle dV,dU\rangle_h,\quad (\Hess_gU)_{i\phi}=0\\
        \Delta_g U=\frac{\exp(-2a)}{V}[\mu^{-2}\partial_x(VU_x)+\partial_y(VU_y)]
    \end{align*}
    where $i,j\in\{x,y\}$. The Ricci tensor of $g$ is given by
    \begin{align}
        \Ric_{xx}&=-(a_{xx}+\mu^2a_{yy})-V^{-1}(\Hess_hV)_{xx}\notag\\
        \Ric_{yy}&=-(\mu^{-2}a_{xx}+a_{yy})-V^{-1}(\Hess_hV)_{yy}\notag\\
        \Ric_{xy}&=-V^{-1}(\Hess_hV)_{xy}\notag\\
        \Ric_{\phi\phi}&=-V\,\Delta_h V,\qquad \Ric_{x\phi}=\Ric_{y\phi}=0\label{eqn:Ricci_expansion}
    \end{align}
    Since $K=-\exp(-2a)(\mu^{-2} a_{xx} + a_{yy})$, the $x$--$y$ block of $\Ric(g)$ is $Kh-V^{-1}\Hess_h V$. Up to positive factors, the $\phi\phi$ component of the first equation in \eqref{eqn:static} and the second equation in \eqref{eqn:static} read
    \begin{align}
        \mu^{-2}\partial_x(UV_x)+\partial_y(UV_y)+\Lambda \exp(2a)UV&=0\quad\text{($\phi\phi$ component)}\notag\\
        \mu^{-2}\partial_x(VU_x)+\partial_y(VU_y)+\Lambda \exp(2a)UV&=0\quad\text{(Laplace Equation)}\label{eqn:eqn_in_conformal_coord1}
    \end{align}
    which is equivalent to
    \begin{align*}
        V^{-1}\tr_h \Hess_h V + \langle p,q\rangle&=-\Lambda\\
        U^{-1}\tr_h \Hess_h U + \langle p,q\rangle&=-\Lambda
    \end{align*}
    With the notation of \cref{lem:eqn_in_conformal_coord}, and using the $x$--$y$ components of the first equation in \eqref{eqn:static}, we conclude that \eqref{eqn:static} is equivalent to
    \begin{equation*}
        A+C=(K-\Lambda)h,\quad \tr_h A = \tr_h C =-\Lambda-\langle p,q\rangle .
    \end{equation*}
    Taking the trace of the first identity gives $K=-\langle p,q\rangle$, hence \eqref{eqn:translated_static}.

    Taking the sum and the difference of the two equations in \eqref{eqn:eqn_in_conformal_coord1}, we get $\Delta_h \xi=-2\Lambda\xi$ and $\Div_h(\xi \nabla_h s)=0$. Finally, $|L|^2-|S|^2=4\langle p,q\rangle=-4K$, which completes the proof of \eqref{eqn:more_relations}.
\end{proof}

\section{Proofs of the Eigenvalue Identities}\label{app_sec:eigenvalue_equations}

\begin{proof}[Proof of \eqref{eqn:equation_of_e}]
    We use the notation and the identities of \cref{lem:eqn_in_conformal_coord}. First,
    \begin{align*}
        \nabla p =U^{-1}\Hess U - \frac{dU \otimes dU}{U^2}&=A-p\otimes p\\
        \nabla q&=C-q\otimes q
    \end{align*}
    Since $e=\frac{\Lambda}{3}+\langle p,q\rangle$ and $A+C=(K-\Lambda)h$, we get
    \begin{align}
        de&=Aq + Cp - \langle p,q\rangle L\notag\\
        &=\frac{1}{2}(K-\Lambda)L + BS - \langle p,q\rangle L\notag\\
        &=BS - \frac{3}{2}eL\label{eqn:equation_of_e_proof1}
    \end{align}
    We also have
    \begin{equation}\label{eqn:equation_of_e_proof2}
        \nabla S=C-A-q\otimes q + p\otimes p=-2B-\frac{1}{2}(L\otimes S + S\otimes L).
    \end{equation}
    Next, using $\Ric_h=Kh$,
    \begin{align}
        \Div_h \Hess U &= d \Delta_h U + \Ric(\nabla U)=d\Delta_h U + KdU\notag\\
        \Div_h A &= -U^{-2}\Hess U \cdot dU + U^{-1}(d\Delta_h U + KdU)\notag\\
        &= -Ap + d\tr A + (\tr A +K)p\label{eqn:equation_of_e_proof3}
    \end{align}
    and similarly for $\Div_h C$. Subtracting the two and using $\tr A=\tr C=K-\Lambda$, we obtain
    \begin{align}
        \Div_h B &= \frac{1}{2}( -Ap + Cq + (2K-\Lambda)(p-q) )\notag\\
        &=\frac{3}{4}eS-\frac{1}{2}BL\\
        \Div_h (BS)&=\langle \Div_h B,S\rangle + \langle B,\nabla S\rangle\notag\\
        &=\frac{3}{4}e|S|^2-\frac{3}{2}\langle BS,L\rangle-4b^2\\
        \Div_h(eL)&=\langle de,L\rangle + e\cdot \Div_h(p+q)\notag\\
        &=\langle de,L\rangle+e\bigl(2(K-\Lambda)-|p|^2 -|q|^2\bigr)\notag\\
        &=\langle de,L\rangle+2e(K-\Lambda)-\frac{e}{2}(|S|^2 + |L|^2)\label{eqn:equation_of_e_proof4}
    \end{align}
    Therefore
    \begin{align}
        \Delta_h e&=\Div_h (de)=\Div_h (BS - \frac{3}{2}eL)\notag\\
        &=\frac{3}{4}e|S|^2 - \frac{3}{2}\langle BS,L\rangle-4b^2 -\frac{3}{2}\langle de,L\rangle-\frac{3e}{2}\Div_h L\notag\\
        &=\frac{3}{4}e|S|^2 -\frac{3}{2}\langle de+\frac{3}{2}eL,L\rangle-4b^2 -\frac{3}{2}\langle de,L\rangle-3(K-\Lambda)e + \frac{3e}{4}(|S|^2 +|L|^2)\notag\\
        &=-3\langle de,L\rangle-4b^2 -3e^2 +4\Lambda e\label{eqn:equation_of_e_proof5}
    \end{align}
    where we used $BS=de+\frac{3}{2}eL$ in the third line and $|S|^2 - |L|^2 =4K$, $K=\frac{\Lambda}{3}-e$ in the last one.
\end{proof}

\begin{proof}[Proof of \eqref{eqn:weighted_Q_identity}]
    Let $z:=\log e$. Then
    \begin{equation*}
        dz = e^{-1}de = e^{-1}(BS-\frac{3}{2}eL)=\frac{BS}{e} -\frac{3}{2}L
    \end{equation*}
    Completing the square gives
    \begin{equation}\label{eqn:weighted_Q_identity_proof1}
        \langle L,dz\rangle + \frac{1}{3}|dz|^2 = \frac{3}{4}|L+\frac{2}{3}dz|^2-\frac{3}{4}|L|^2
    \end{equation}
    Moreover, $L+\frac{2}{3}dz=\frac{2}{3e}BS$, and $B^2=b^2\,\mathrm{Id}$ since $B$ is a trace-free symmetric $2$-tensor on a surface, so
    \begin{equation}\label{eqn:weighted_Q_identity_proof2}
        |L+\frac{2}{3}dz|^2=\frac{4}{9e^2}|BS|^2=\frac{4b^2}{9e^2}|S|^2=Q_D|S|^2
    \end{equation}
    By \eqref{eqn:equation_of_e_proof5},
    \begin{equation}
        \Delta_h z = e^{-1}\Delta_h e - \frac{|de|^2}{e^2}=-3\langle L,dz\rangle+4\Lambda -3e -\frac{4b^2}{e}-|dz|^2
    \end{equation}
    and therefore, using $K=\frac{\Lambda}{3}-e$, \eqref{eqn:weighted_Q_identity_proof1} and \eqref{eqn:weighted_Q_identity_proof2},
    \begin{align}
        K-\frac{1}{3}\Delta_h z&=\frac{\Lambda}{3}-e +\langle L,dz\rangle-\frac{4}{3}\Lambda +e +\frac{4b^2}{3e}+\frac{1}{3}|dz|^2\notag\\
        &=-\Lambda +\frac{3}{4}(Q_D|S|^2 - |L|^2)+\frac{4b^2}{3e}\notag\\
        &=-\Lambda +\frac{3}{4}(Q_D-1)|L|^2+Q_D\Lambda+Q_D(3K-\Lambda)+\frac{4b^2}{3e}\notag\\
        &=(Q_D-1)(\Lambda + \frac{3}{4}|L|^2)
    \end{align}
    In the last two steps we used $|S|^2-|L|^2=4K$ and $Q_D(3K-\Lambda)=-3eQ_D=-\frac{4b^2}{3e}$.
\end{proof}

\section*{Use of AI tools}
The author used GPT-Astra-6 to conduct numerical experiments.
The results of these experiments prompted the author to consult \cite{BL26}.
GPT-Astra-6 also generated initial drafts of the proofs of \cref{prop:separation_metric} and \cref{thm:main}, and assisted in drafting the proofs in \cref{sec:conformal_coord,sec:weyl_eigen}. 
This paper does not contain any AI generated text.

\section*{Acknowledgments}
The author thanks Chao Li for suggesting this problem and for his guidance and many helpful discussions.
The author also thanks him for his careful reading of the manuscript and many valuable suggestions for improving the exposition.

\bibliographystyle{amsfirst-doi}
\bibliography{refs}

\providecommand{\bysame}{\leavevmode\hbox to3em{\hrulefill}\thinspace}
\providecommand{\MR}{\relax\ifhmode\unskip\space\fi MR }
\providecommand{\MRhref}[2]{%
  \href{http://www.ams.org/mathscinet-getitem?mr=#1}{#2}
}
\providecommand{\href}[2]{#2}
\begin{thebibliography}{10}

\bibitem{Isr67}
W.~Israel, \emph{Event horizons in static vacuum space-times}, Phys. Rev. \textbf{164} (1967), no.~5, 1776--1779. \href{https://doi.org/10.1103/PhysRev.164.1776}{doi:10.1103/PhysRev.164.1776}.

\bibitem{BMA87}
G.~L. Bunting and A.~K.~M. {Masood-ul-Alam}, \emph{Nonexistence of multiple black holes in asymptotically {Euclidean} static vacuum space-time}, Gen. Relativity Gravitation \textbf{19} (1987), no.~2, 147--154. \href{https://doi.org/10.1007/BF00770326}{doi:10.1007/BF00770326}.

\bibitem{CCH12}
P.~T. Chru{\'s}ciel, J.~{Lopes Costa}, and M.~Heusler, \emph{Stationary black holes: {U}niqueness and beyond}, Living Rev. Relativ. \textbf{15} (2012), 7. \href{https://doi.org/10.12942/lrr-2012-7}{doi:10.12942/lrr-2012-7}.

\bibitem{BGH84}
W.~Boucher, G.~W. Gibbons, and G.~T. Horowitz, \emph{Uniqueness theorem for {anti-de Sitter} spacetime}, Phys. Rev. D \textbf{30} (1984), no.~12, 2447--2451. \href{https://doi.org/10.1103/PhysRevD.30.2447}{doi:10.1103/PhysRevD.30.2447}.

\bibitem{CS01}
P.~T. Chru{\'s}ciel and W.~Simon, \emph{Towards the classification of static vacuum spacetimes with negative cosmological constant}, J. Math. Phys. \textbf{42} (2001), no.~4, 1779--1817. \href{https://doi.org/10.1063/1.1340869}{doi:10.1063/1.1340869}.

\bibitem{GSW03}
G.~J. Galloway, S.~Surya, and E.~Woolgar, \emph{On the geometry and mass of static, asymptotically {AdS} spacetimes, and the uniqueness of the {AdS} soliton}, Comm. Math. Phys. \textbf{241} (2003), no.~1, 1--25. \href{https://doi.org/10.1007/s00220-003-0912-7}{doi:10.1007/s00220-003-0912-7}.

\bibitem{dS17}
W.~de~Sitter, \emph{On {Einstein's} theory of gravitation and its astronomical consequences. {Third} paper}, Monthly Notices Roy. Astronom. Soc. \textbf{78} (1917), no.~1, 3--28. \href{https://doi.org/10.1093/mnras/78.1.3}{doi:10.1093/mnras/78.1.3}.

\bibitem{Kot18}
F.~Kottler, \emph{{\"Uber die physikalischen Grundlagen der Einsteinschen Gravitationstheorie}}, Ann. Phys. \textbf{361} (1918), no.~14, 401--462. \href{https://doi.org/10.1002/andp.19183611402}{doi:10.1002/andp.19183611402}.

\bibitem{Nar50}
H.~Nariai, \emph{On some static solutions of {Einstein's} gravitational field equations in a spherically symmetric case}, Sci. Rep. Tohoku Univ. Ser.~I \textbf{34} (1950), 160--167, reprinted in Gen. Relativity Gravitation \textbf{31} (1999), no.~6, 951--961. \href{https://doi.org/10.1023/A:1026698508110}{doi:10.1023/A:1026698508110}.

\bibitem{Nar51}
\bysame, \emph{On a new cosmological solution of {Einstein's} field equations of gravitation}, Sci. Rep. Tohoku Univ. Ser.~I \textbf{35} (1951), 46, reprinted in Gen. Relativity Gravitation \textbf{31} (1999), no.~6, 963--971. \href{https://doi.org/10.1023/A:1026602724948}{doi:10.1023/A:1026602724948}.

\bibitem{Kob82}
O.~Kobayashi, \emph{A differential equation arising from scalar curvature function}, J. Math. Soc. Japan \textbf{34} (1982), no.~4, 665--675. \href{https://doi.org/10.2969/jmsj/03440665}{doi:10.2969/jmsj/03440665}.

\bibitem{Laf83}
J.~Lafontaine, \emph{Sur la g{\'e}om{\'e}trie d'une g{\'e}n{\'e}ralisation de l'{\'e}quation diff{\'e}rentielle d'{Obata}}, J. Math. Pures Appl. (9) \textbf{62} (1983), no.~1, 63--72.

\bibitem{Amb17}
L.~Ambrozio, \emph{On static three-manifolds with positive scalar curvature}, J. Differential Geom. \textbf{107} (2017), no.~1, 1--45. \href{https://doi.org/10.4310/jdg/1505268028}{doi:10.4310/jdg/1505268028}.

\bibitem{Shen97}
Y.~Shen, \emph{A note on {Fischer--Marsden's} conjecture}, Proc. Amer. Math. Soc. \textbf{125} (1997), no.~3, 901--905. \href{https://doi.org/10.1090/S0002-9939-97-03635-6}{doi:10.1090/S0002-9939-97-03635-6}.

\bibitem{BM18}
S.~Borghini and L.~Mazzieri, \emph{On the mass of static metrics with positive cosmological constant: {I}}, Classical Quantum Gravity \textbf{35} (2018), no.~12, 125001. \href{https://doi.org/10.1088/1361-6382/aac081}{doi:10.1088/1361-6382/aac081}.

\bibitem{BM20}
\bysame, \emph{On the mass of static metrics with positive cosmological constant: {II}}, Comm. Math. Phys. \textbf{377} (2020), no.~3, 2079--2158. \href{https://doi.org/10.1007/s00220-020-03739-8}{doi:10.1007/s00220-020-03739-8}.

\bibitem{BCM23}
S.~Borghini, P.~T. Chru{\'s}ciel, and L.~Mazzieri, \emph{On the uniqueness of {Schwarzschild--de Sitter} spacetime}, Arch. Ration. Mech. Anal. \textbf{247} (2023), no.~2, Paper No.~22. \href{https://doi.org/10.1007/s00205-023-01860-1}{doi:10.1007/s00205-023-01860-1}.

\bibitem{KL24}
D.~Katona and J.~Lucietti, \emph{Uniqueness of the extremal {Schwarzschild de Sitter} spacetime}, Lett. Math. Phys. \textbf{114} (2024), no.~1, Paper No.~18. \href{https://doi.org/10.1007/s11005-023-01761-0}{doi:10.1007/s11005-023-01761-0}.

\bibitem{DGSW23}
O.~J.~C. Dias, G.~W. Gibbons, J.~E. Santos, and B.~Way, \emph{Static black binaries in {de Sitter} space}, Phys. Rev. Lett. \textbf{131} (2023), no.~13, 131401. \href{https://doi.org/10.1103/PhysRevLett.131.131401}{doi:10.1103/PhysRevLett.131.131401}.

\bibitem{LR26a}
P.~G. LeFloch and L.~Rozoy, \emph{Existence of static axisymmetric solutions to the {Einstein} equations}, preprint, 2026. \href{https://arxiv.org/abs/2610.34555}{arXiv:2610.34555}.

\bibitem{LR26b}
\bysame, \emph{{Schwarzschild--de Sitter} space is not rigid}, preprint, 2026. \href{https://arxiv.org/abs/2611.31019}{arXiv:2611.31019}.

\bibitem{McC26}
S.~McCormick, \emph{Static systems with many black holes and positive cosmological constant}, preprint, 2026. \href{https://arxiv.org/abs/2612.13691}{arXiv:2612.13691}.

\bibitem{Ozu26}
T.~Ozuch, \emph{Positive {Einstein} metrics on infinitely many four-manifolds}, preprint, 2026. \href{https://arxiv.org/abs/2610.08052}{arXiv:2610.08052}.

\bibitem{LS26}
M.~Li and S.~Sun, \emph{Compact toric {Einstein} four-manifolds}, preprint, 2026. \href{https://arxiv.org/abs/2610.10425}{arXiv:2610.10425}.

\bibitem{BL26}
K.~Broder and R.~A. Lafuente, \emph{{$T^2$}-invariant {Einstein} metrics on closed {$4$}-manifolds}, preprint, 2026. \href{https://arxiv.org/abs/2610.18219}{arXiv:2610.18219}.

\bibitem{CS26}
A.~C.-P. Chu and D.~Stern, \emph{A variational construction for {Einstein} metrics on connected sums of {$S^2\times S^2$}}, preprint, 2026. \href{https://arxiv.org/abs/2610.29882}{arXiv:2610.29882}.

\bibitem{LV73}
O.~Lehto and K.~I. Virtanen, \emph{Quasiconformal mappings in the plane}, second ed., Grundlehren der mathematischen Wissenschaften, vol. 126, Springer, New York--Heidelberg, 1973. \href{https://doi.org/10.1007/978-3-642-65513-5}{doi:10.1007/978-3-642-65513-5}.

\bibitem{Der83}
A.~Derdzi{\'n}ski, \emph{Self-dual {K\"ahler} manifolds and {Einstein} manifolds of dimension four}, Compositio Math. \textbf{49} (1983), no.~3, 405--433, \href{https://www.numdam.org/article/CM_1983__49_3_405_0.pdf}{numdam.org}.

\bibitem{Wu21}
P.~Wu, \emph{{Einstein} four-manifolds with self-dual {Weyl} curvature of nonnegative determinant}, Int. Math. Res. Not. IMRN \textbf{2021} (2021), no.~2, 1043--1054. \href{https://doi.org/10.1093/imrn/rnz238}{doi:10.1093/imrn/rnz238}.

\bibitem{Pet16}
P.~Petersen, \emph{{Riemannian} geometry}, third ed., Graduate Texts in Mathematics, vol. 171, Springer, Cham, 2016. \href{https://doi.org/10.1007/978-3-319-26654-1}{doi:10.1007/978-3-319-26654-1}.

\bibitem{Ahl21}
L.~V. Ahlfors, \emph{Complex analysis: {A}n introduction to the theory of analytic functions of one complex variable}, third ed., AMS Chelsea Publishing, vol. 385, American Mathematical Society, Providence, RI, 2021.

\bibitem{GT}
D.~Gilbarg and N.~S. Trudinger, \emph{Elliptic partial differential equations of second order}, Classics in Mathematics, Springer, Berlin, 2001, reprint of the 1998 edition. \href{https://doi.org/10.1007/978-3-642-61798-0}{doi:10.1007/978-3-642-61798-0}.

\bibitem{Bes87}
A.~L. Besse, \emph{{Einstein} manifolds}, Ergebnisse der Mathematik und ihrer Grenzgebiete (3), vol.~10, Springer, Berlin, 1987. \href{https://doi.org/10.1007/978-3-540-74311-8}{doi:10.1007/978-3-540-74311-8}.

\bibitem{KR16}
W.~K{\"u}hnel and H.-B. Rademacher, \emph{Conformally {Einstein} product spaces}, Differential Geom. Appl. \textbf{49} (2016), 65--96. \href{https://doi.org/10.1016/j.difgeo.2016.07.005}{doi:10.1016/j.difgeo.2016.07.005}.

\end{thebibliography}

\end{document}